\documentclass[12pt]{article}
\usepackage[utf8]{inputenc}
\usepackage[top=2.54cm, bottom=2.54cm, left=2.80cm, right=2.80cm]{geometry}
\usepackage{amsmath}
\usepackage{amssymb}
\usepackage{amsthm}
\usepackage{fancyhdr}
\usepackage{latexsym}
\usepackage{mathrsfs}
\usepackage{wasysym}
\usepackage{fancyhdr}
\usepackage{float}
\usepackage{graphicx}
\usepackage[numbers,sort&compress]{natbib}
\usepackage{setspace}
\allowdisplaybreaks[4]

\begin{document}
\begin{spacing}{1.1}
\title{Linear Tur\'{a}n problems for forbidding a triangle together with $P_5$ or $P_4'$ in linear 3-graphs}
\author{Yalong Wu$^{a}$, Ping Li$^{b}$, Lei Zhang$^{a,c,d}$, Haizhen Ren$^{a,c,d}$ \thanks{Email addresses: yasloungwu@163.com, lp-math@snnu.edu.cn, shuxuezhanglei@163.com, renhaizhen@qhnu.edu.cn }\\
\small $^a$Department of Mathematics and Statistics, Qinghai Normal University,\\ \small Xining, China\\
\small $^b$Department of Mathematics and Statistics, Shaanxi Normal University,\\ \small Xi'an, China\\
\small $^c$Academy of Plateau, Science and Sustainability, Xining, China\\
\small $^d$The State Key Laboratory of Tibetan Information Processing and Application, \\
\small Xining, China\\}
\date{}
\maketitle
\begin{abstract}
Given a family of linear $r$-graphs $\mathcal{H}$, the linear Tur\'{a}n number $ex_r^{lin}(n,\mathcal{H})$ is defined as the maximum number of edges of all $\mathcal{H}$-free linear $r$-graphs on $n$ vertices. Gy\'{a}rf\'{a}s et al.(\textit{Eur. J. Comb.}, 2022) initiated the study of linear Tur\'{a}n problems of some lower trees in linear 3-graphs, such as $P_3$, $P_4$ and crown $E_4$. By analyzing the proofs of linear Tur\'{a}n problems of these low-order trees, we observe that $C_3$ structures appear abundantly within them. Recently, Zhang, Broersma, and Wang(\textit{Electron. J. Combin}, 2025) studied $k$-crowns and derived the optimal upper bound for their linear Tur\'{a}n numbers. Motivated by these results, we initiate the study of linear Tur\'{a}n numbers for hypergraphs forbidding both $C_3$ and certain small trees in 3-graph. By using a new method, we derive a sharp upper bound of linear Tur\'{a}n number of $\{C_3,P_5\}$. Furthermore, let $P_4=x_1e_1x_3e_2x_5e_3x_7e_4x_9$ be a linear 3-graph, and let $P_4'$ be obtained by adding a pendant edge to $x_5$. We also derive a sharp upper bound of linear Tur\'{a}n number of $\{C_3,P_4'\}$ by using a similar method.
\end{abstract}

{\bf AMS}\,: 05C35; 05C65


\section{Introduction}

\noindent

 The notion of hypergraph is a generalization of graph. A hypergraph $H$ consists of a vertex set $V(H)$ and edge set $E(H)$, where each edge $e\in E(H)$ is a subset of $V(H)$. If for any $h\in E(H)$, we have $|h|=r$, then the hypergraph $H$ is called an $r$-uniform hypergraph (or $r$-graph for short). When $r=2$, it is obviously a simple graph. When $r=3,4$, this hypergraph is usually called a triple system and a quadruple system respectively. For any $x\in V(H)$, $d(x)$ denotes the degree of vertex $x$, which is the number of edges containing vertex $x$. Let $A\subseteq V(H)$, $H-A$ is the subhypergraph of $H$ obtained by deleting vertices of $A$ and edges incident to any vertex of $A$. The induced subhypergraph $H[A]$ denotes the subhypergraph $H-(V(H)-A)$. For $h,g\in E(H)$, if $h\cap g\neq \emptyset$, then we say that $h$ and $g$ are intersecting. A linear hypergraph $H$ is one in which any two edges of $H$ intersect in at most one vertex.

An $r$-graph is called a linear path $P_k=v_0h_1v_1h_2\cdots v_{k-1}h_kv_k$ of length $k$ if edge set $\{h_1,h_2,\cdots,h_k\}$ satisfy the following conditions: for $1\leq i\leq k-1$, $h_i\cap h_{i+1}=v_i$; $h_i\cap h_j=\emptyset$ if and only if $|i-j|\geq 2$. An $r$-graph is called a linear cycle $C_k=v_0h_1v_1h_2\cdots v_{k-1}h_kv_0$ of length $k$ if edge set $\{h_1,h_2,\cdots,h_k\}$ satisfy the following conditions: for $1\leq i\leq k-1$, $h_i\cap h_{i+1}=v_i$ and $h_k\cap h_1=v_0$; $h_i\cap h_j=\emptyset$ if and only if $2\leq |i-j|\leq k-2$. In this paper we simplify the linear path and linear cycle to path and cycle respectively without ambiguity. Meanwhile, for simplicity, we omit all vertices in the alternating sequences and use the edge sequence $h_1h_2\cdots h_k$ to represent both $P_k$ and $C_k$. For complex cases, however, we retain all vertices for better clarity. An $r$-graph $H$ is called connected if there exists at least one path between any pair of vertices of $H$. An $r$-graph is a tree if it is connected and contains no cycles. An $r$-graph is a forest if it contains no cycles. Obviously, for any forest $T$ with $n$ vertices and $k$ components, $r-1$ divides $n-k$, and $\frac{n-k}{r-1}$ equals the number of edges of $T$. A $3$-graph is called a crown $E_4$ if it is constructed by three disjoint edges and an additional edge which intersects each of the previous edges in exactly one vertex.

The Tur\'{a}n number in general hypergraphs has been studied comprehensively, and more details can be found in the surveys \cite{1,2,3,4} and the book \cite{5}. Here, we consider a recently popular research direction. Given an $r$-graph $H$ and a family of $r$-graphs $\mathcal{H}$, we say that $H$ is $\mathcal{H}$-free if for any $F\in \mathcal{H}$, $H$ contains no copy of $F$ as a subhypergraph. The linear Tur\'{a}n number $\mathrm{ex}_r^{\mathrm{lin}}(n,\mathcal{H})$ denotes the maximum number of hyperedges in an $\mathcal{H}$-free $r$-uniform linear hypergraph on $n$ vertices.

The investigation of linear Tur\'{a}n-type problems dates back to 1978, when Ruzsa and Szemer\'{e}di \cite{6} established upper bounds for the number of triples in triple systems avoiding linear triangles. Nevertheless, the formal definition and notation of the linear Tur\'{a}n number were first introduced in \cite{7} by Clayton Collier-Cartaino, Graber and Jiang. They proved that
\[
\mathrm{ex}_r^{\mathrm{lin}}(n,C_k)\leq \alpha_{k,r}n^{1+\frac{1}{\lfloor\frac{k}{2}\rfloor}},
\]
where $C_k$ stands for a linear cycle and $\alpha_{k,r}$ is a positive constant depending only on $k$ and $r$.

For further results concerning linear Tur\'{a}n numbers, we refer the readers to \cite{8,9,10,11,12}. In what follows, we briefly summarize recent advances concerning small hypertrees. In 2022, Gy\'{a}rf\'{a}s et al. \cite{13} started the systematic study of linear Tur\'{a}n numbers for various small trees in linear $3$-graphs. Their main results are presented as follows.

\vspace{2mm}
{\raggedright \bf {Theorem 1.1.}}\ \cite{13} \textit{$ex_3^{lin}(n,P_3)\leq n$. Equality holds if and only if linear triple system is the union of disjoint Fano planes.}

\vspace{2mm}
{\raggedright \bf {Theorem 1.2.}}\ \cite{13} \textit{$ex_3^{lin}(n,P_4)\leq \frac{4}{3}n$. Equality holds if and only if linear triple system is the union of disjoint affine planes of order $3$.}

\vspace{2mm}
{\raggedright \bf {Theorem 1.3.}}\ \cite{13} \textit{$ex_3^{lin}(n,P_k)\leq 1.5kn$.}

\vspace{2mm}
{\raggedright \bf {Theorem 1.4.}}\ \cite{13}
\[6\lfloor\frac{n-3}{4}\rfloor+\varepsilon\leq ex_3^{lin}(n,E_4)\leq 2n,
\]
\textit{where $\varepsilon=0$ if $n-3\equiv 0,1(mod\ 4)$, $\varepsilon=1$ if $n-3\equiv 2(mod\ 4)$, and $\varepsilon=3$ if $n-3\equiv 3(mod\ 4)$.}
\vspace{2mm}

Zhang and Wang \cite{14} generalized some results in \cite{13} to linear quadruple systems by using essentially the same method. In 2024, Zhang and Yuan \cite{15} obtained an upper bound for the linear Tur\'{a}n number of $P_k$ in $r$-graphs, which generalized the result on $P_k$ in linear triple systems from \cite{13} to linear $r$-graphs. While the exact linear Tur\'{a}n numbers for $P_3$ and $P_4$ in linear triple systems have been determined in \cite{13}, the problem remains open for $P_k$ with $k\geq 5$. The best known bound to date is given by Theorem 1.3.

For further research on the crown $E_4$, readers can refer to \cite{16,17,18,19,20}. So far, the best result was established by Tang et al. \cite{20}, which is stated as follows.

\vspace{2mm}
{\raggedright \bf {Theorem 1.5.}}\ \cite{20} \textit{Let $G$ be any $E_4$-free linear $3$-graph on $n$ vertices. Then $|E(G)|\leq \frac{3(n-s)}{2}$, where $s$ denotes the number of vertices in $G$ with degree at least $6$.}
\vspace{2mm}

In 2025, Zhang et al.\cite{17} generalized the notion of a crown to linear $r$-graphs for $r\geq 3$, and also generalized Theorem 1.5 to linear $r$-graphs. An $r$-crown $C_{1r}$ is a linear $r$-graph on $r^2$ vertices and $r+1$ edges obtained from $r$ pairwise disjoint edges by adding one edge that intersects each of them in exactly one vertex. Let $C^{\ast}$ denote the following linear $r$-graph on $r^2-r+3$ vertices and $r+1$ edges. It consists of a set of $r-2$ edges $\{e_1,e_2,\cdots,e_{r-2}\}$ that intersect in exactly one vertex $v$, two additional edges $e_{r-1}$ and $e_r$ that are also disjoint from $\{e_1,e_2,\cdots,e_{r-2}\}$, and one additional edge $e$ intersecting each edge of $\{e_1,e_2,\cdots,e_r\}$ in exactly one vertex except $v$. The result is as follows.

\vspace{2mm}
{\raggedright \bf {Theorem 1.6.}}\ \cite{17} \textit{Let $G$ be any $\{C_{1r},C^{\ast}\}$-free linear $r$-graph on $n$ vertices, and let $s$ denote the number of vertices with degree at least $(r-1)^2+2$. Then $|E(G)|\leq \frac{r(r-2)(n-s)}{r-1}$.}
\vspace{2mm}

The Tur\'{a}n problems for two graphs date back to 1976, when Chv\'{a}tal and Hanson\cite{21} studied the Tur\'{a}n number $ex_2(n,\{K_{1,t},M_s\})$, where $K_{1,t}$ is a star and $M_s$ is a matching. Unlike the Tur\'{a}n problems for two graphs, there is no definite foundational reference for Tur\'{a}n problems concerning two hypergraphs, which gradually emerged as the research on hypergraph Tur\'{a}n problems developed in depth. For instance, Zhang et al.\cite{17} investigated the linear Tur\'{a}n number of $\{C_{1r},C^{\ast}\}$, but they did not determine the linear Tur\'{a}n number of either $C_{1r}$ or $C^{\ast}$, which remains an open problem proposed in their work.

After Gy\'{a}rf\'{a}s et al. settled the linear Tur\'{a}n problems for several small trees, the values of $ex_4^{lin}(n,P_3)$ and $ex_4^{lin}(n,P_4)$ were obtained in \cite{14}. In \cite{15}, $ex_r^{lin}(n,P_3)$ was determined, while $ex_r^{lin}(n,P_4)$ is still unknown. It follows that even for $P_4$, it is quite challenging to obtain the exact value of the linear Tur\'{a}n number $ex_r^{lin}(n,P_4)$. As for the crown $E_4$, only the upper bound of its linear Tur\'{a}n number is available. By analyzing the proofs related to linear Tur\'{a}n problems of these small trees, we find that $C_3$-type structures appear frequently. Inspired by this fact, we start to study linear Tur\'{a}n numbers of hypergraphs that simultaneously forbid $C_3$ and certain small trees.

\section{Main results}

\noindent

\vspace{2mm}
{\raggedright \bf {Definition 2.1.}}\ \textit{Let
\[
e_1=x_1x_2x_3, \qquad
e_2=x_3x_4x_5, \qquad
e_3=x_5x_6x_7, \qquad
e_4=x_7x_8x_9, \qquad
e_5=x_9x_{10}x_1,
\]
be a $C_5$. Define $H^\ast$ by adding
\[
e_6=x_1x_6x_{11},\qquad
e_7=x_5x_{12}x_{10},\qquad
e_8=x_2x_{12}x_8,\qquad
e_9=x_8x_4x_{11}.
\]}

\vspace{2mm}
{\raggedright \bf {Definition 2.2.}}\ \textit{Let
\[e_1=x_1x_2x_3,\qquad
e_2=x_3x_4x_5,\qquad
e_3=x_5x_6x_7,\qquad
e_4=x_7x_8x_9.
\]
be a $P_4$. Define $P_4'$ by adding
\[e_5=x_5x_{10}x_{11}.
\]}

\vspace{2mm}
{\raggedright \bf {Definition 2.3.}}\ \textit{Let
\[e_1=x_1x_2x_3,\qquad
e_2=x_3x_4x_5,\qquad
e_3=x_5x_6x_7,\qquad
e_4=x_7x_8x_1.
\]
be a $C_4$. Define $H'$ by adding
\[e_5=x_2x_6x_9, \qquad e_6=x_4x_8x_9.
\]}

$H^\ast$, $P_4'$ and $H'$ are shown in Figure 1. Since $|V(C_3)|=6$ and $|V(H^\ast)|=|V(H')|=11$, we only consider the linear Tur\'{a}n numbers $ex_3^{lin}(n,\{C_3,P_5\})$ and $ex_3^{lin}(n,\{C_3,P_4'\})$ for $n\geq 6$. By adopting a new approach, we establish a sharp upper bound for the linear Tur\'{a}n number $ex_3^{lin}(n,\{C_3,P_5\})$.

\begin{figure}[!hbpt]
\begin{center}
\includegraphics[scale=0.6]{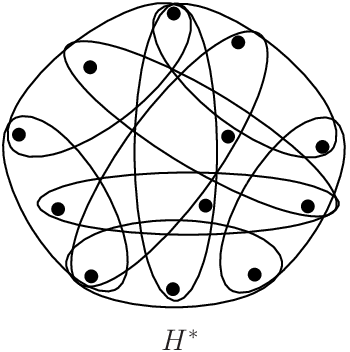}\hspace{20pt}
\includegraphics[scale=0.6]{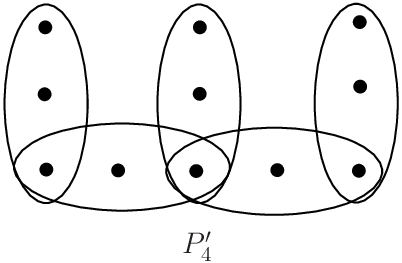}\hspace{20pt}
\includegraphics[scale=0.6]{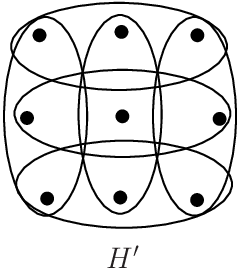}
\end{center}
\caption{: Hypergraphs $H^\ast$, $P_4'$ and $H'$}
\end{figure}

\vspace{2mm}
{\raggedright \bf {Theorem 2.1.}}\ \textit{For $n\geq 6$, we have $ex_3^{lin}(n,\{C_3,P_5\})\leq \frac{3n}{4}$. When $n\equiv 0 \pmod {12}$, a disjoint union of $H^\ast$ is one such extremal 3-graph achieving the upper bound.}
\vspace{2mm}




We also derive a sharp upper bound for the linear Tur\'{a}n number $\{C_3,P_4'\}$ by a similar method.

\vspace{2mm}
{\raggedright \bf {Theorem 2.2.}}\ \textit{Let $n\geq 6$, we have $ex_3^{lin}(n,\{C_3,P_4'\})\leq \frac{2n}{3}$. When $n\equiv 0 \pmod {9}$, a disjoint union of $H'$ is one such extremal 3-graph achieving the upper bound.}
\vspace{2mm}

\section{Proof of Theorem 2.1.}

\noindent

\begin{proof}
Let $H$ be a minimal counterexample, i.e., a $\{C_3,P_5\}$-free linear $3$-graph on $n$ vertices with $|E(H)|>\frac{3n}{4}$. Moreover, $H$ must be connected. If not, some connected components of $H$ would also be a counterexample, which contradicts the minimality of $H$. Since $|E(H)|>\frac{3n}{4}>\frac{n-1}{2}$, $H$ must contain a cycle. Furthermore, as $H$ is $\{C_3,P_5\}$-free, $H$ contains either $C_4$ or $C_5$: longer cycles contain $P_5$. For $n\le 7$, $H$ cannot contain $C_4$. Thus we only discuss the case $n\ge 8$. In what follows, we complete the proof by discussing Cases 3.1-3.2 based on the length of the longest cycle in $H$.

\vspace{2mm}
{\raggedright \bf {Case 3.1.\ When the longest cycle in $H$ is $C_4$.}}
\vspace{2mm}

Fix a $C_4$
\[e_1=x_1x_2x_3, \qquad
e_2=x_3x_4x_5, \qquad
e_3=x_5x_6x_7, \qquad
e_4=x_7x_8x_1.
\]

Let $A=\{x_1,x_3,x_5,x_7\}$ and $B=\{x_2,x_4,x_6,x_8\}$. We will prove that all vertices in $H$ have degree at most 2, which will contradict $|E(H)|>\frac{3n}{4}$. This is established in Claims 3.1–3.3.

\vspace{2mm}
{\raggedright \bf {Claim 3.1.}}\ \textit{For $\forall x\in A\subset V(H)$, the degree of vertex $x$ in $H$ is equal to 2.}

\vspace{2mm}
{\raggedright \bf {The proof of Claim 3.1.}}
Take $x_1\in A$. It suffices to prove that $d(x_1)=2$. Assume $d(x_1)\geq 3$, and let $e_5$ be the third edge incident to $x_1$ in $C_4$. Since $H$ is a linear hypergraph, $e_5$ cannot be incident to $x_2$, $x_3$, $x_7$ or $x_8$. If $e_5$ is incident to $x_4$, $x_5$ or $x_6$, then a $C_3$ is formed, a contradiction. Therefore, $e_5$ cannot be incident to any of the remaining vertices in $C_4$.

Let $e_5=x_1x_9x_{10}$, and define $H_1$(for the convenience of readers, all Figures used in this section are collected in Appendix $\mathrm{I}$) by adding $e_5$ to $C_4$. We claim that at least one vertex among $x_9$ and $x_{10}$ has degree at least 2, otherwise let $d(x_9)=d(x_{10})=1$, then
\[
|E(H-\{x_9,x_{10}\})|=|E(H)|-1>\frac{3n}{4}-1=\frac{3(n-\frac{4}{3})}{4}>\frac{3(n-2)}{4}.
\]
Therefore, $H-\{x_9,x_{10}\}$ is smaller counterexample than $H$. Without loss of generality, assume $d(x_9)\geq 2$, and let $e_6$ be the second edge incident to $x_9$ in $H_1$. Since $H$ is a linear hypergraph, $e_6$ cannot be incident to $x_1$ or $x_{10}$. If $e_6$ is not incident to any of the remaining vertices in $H_1$, then $e_6e_5e_1e_2e_3$ form a $P_5$, a contradiction. If $e_6$ is incident to $x_2$, $x_3$, $x_7$ or $x_8$, then a $C_3$ is formed, a contradiction. Similarly, $e_6$ is not incident to both $x_4$ and $x_6$, otherwise $e_6e_2e_3$ form a $C_3$. But if $e_6$ is incident to either $x_4$ or $x_6$, then $C_5$ appears, contradicting the assumption. Therefore, $d(x_9)= 2$ and $e_6$ must be incident to $x_5$.

Let $e_6=x_9x_5x_{11}$, and define $H_2$ by adding $e_6$ to $H_1$. Similarly, suppose $d(x_{10})\geq 2$, and let $e_7$ be the second edge incident to $x_{10}$ in $H_2$. We conclude that $e_7$ must also be incident to $x_5$, but then $e_5e_6e_7$ form a $C_3$, a contradiction. Therefore, we conclude $d(x_{10})=1$. By the same argument, we also conclude $d(x_{11})=1$, then
\[
|E(H-\{x_9,x_{10},x_{11}\})|=|E(H)|-2>\frac{3n}{4}-2=\frac{3(n-\frac{8}{3})}{4}>\frac{3(n-3)}{4}.
\]
Therefore, $H-\{x_9,x_{10},x_{11}\}$ is smaller counterexample than $H$.

Hence, for $\forall x\in A\subset V(H)$, the degree of vertex $x$ in $H$ is equal to 2.  \hfill $\square$
\vspace{2mm}

{\raggedright \bf {Claim 3.2.}}\ \textit{For $\forall x\in B\subset V(H)$, the degree of vertex $x$ in $H$ is at most 2.}

\vspace{2mm}
{\raggedright \bf {The proof of Claim 3.2.}}
Take $x_2\in B$. It suffices to prove that $d(x_2)\leq 2$. Assume $d(x_2)\geq 2$, and let $e_5$ be the second edge incident to $x_2$ in $C_4$. We consider two cases: $(i)$ and $(ii)$.

\vspace{2mm}
{\raggedright \bf {$(i)$}}\ \textit{Let $e_5=x_2x_9x_{10}$, and define $H_3$ by adding $e_5$ to $C_4$.}
\vspace{2mm}

Similarly, we claim that at least one vertex among $x_9$ and $x_{10}$ has degree at least 2 in $H_3$, otherwise let $d(x_9)=d(x_{10})=1$, then $H-\{x_9,x_{10}\}$ is smaller counterexample than $H$. Without loss of generality, assume $d(x_9)\geq 2$, and let $e_6$ be the second edge incident to $x_9$ in $H_3$. Since $H$ is a linear hypergraph, $e_6$ cannot be incident to $x_2$ or $x_{10}$. If $e_6$ is not incident to any of the remaining vertices in $H_3$, then $e_6e_5e_1e_2e_3$ form a $P_5$, a contradiction. If $e_6$ is incident to $x_1$, $x_3$, $x_5$ or $x_7$, then this contradicts Claim 3.1. If $e_6$ is incident to $x_6$, then $e_6$ is not incident $x_4$ or $x_8$, otherwise a $C_3$ is formed. But under this condition,
\[x_2e_5x_9e_6x_6e_3x_5e_2x_3e_1x_2\]
form a $C_5$, contradicting the assumption. Hence, $e_6$ is necessarily incident to $x_4$ or $x_8$. Nevertheless, if $e_6$ is incident to exactly one vertex among $x_4$ and $x_8$, then a $P_5$ is formed. Consequently, we derive $d(x_9)=2$, which implies that $e_6$ must be incident to both $x_4$ and $x_8$.

Let $e_6=x_9x_4x_8$, and define $H_4$ by adding $e_6$ to $H_3$. Similarly, suppose $d(x_{10})\geq 2$, and let $e_7$ be the second edge incident to $x_{10}$ in $H_4$. We conclude that $e_7$ must also be incident to both $x_4$ and $x_8$, but this contradicts linearity of $H$. Consequently, $d(x_{10})=1$. By the same argument,
\[x_2e_1x_3e_2x_4e_6x_9e_5x_2\]
can form a new $C_4$ in $H_4$. Consequently, we also deduce that $d(x_6)=1$. Therefore, by Claim 3.1, we conclude that $H\cong H_4$, and $d(x)\leq 2$ for any vertex $x\in V(H)$. This implies that
 \[|E(H)|=\frac{1}{3}\sum_{x\in V(H)}d(x)\leq \frac{2n}{3},\]
contradicting $|E(H)|>\frac{3n}{4}$.

\vspace{2mm}
{\raggedright \bf {$(ii)$}}\ \textit{Let $e_5=x_2x_6x_9$, and define $H_5$ by adding $e_5$ to $C_4$.}
\vspace{2mm}

In $H_5$, since
\[x_2e_1x_3e_2x_5e_3x_6e_5x_2\]
form a new $C_4$, according to Claim 3.1, $d(x_2)\leq 2$. Similarly, $d(x_6)\leq 2$. By the same argument, for $\forall x\in \{x_4,x_8,x_9\}$, we conclude that the second edge $e_6$ incident to $x$ must be $x_4x_8x_9$ and $d(x)\leq 2$. Define $H_6$ by adding $e_6=x_4x_8x_9$ to $H_5$. Consequently, we conclude that $H\cong H_5$ or $H\cong H_6$, and  $d(x)\leq 2$ for any vertex $x\in V(H)$. This implies that
\[|E(H)|=\frac{1}{3}\sum_{x\in V(H)}d(x)\leq \frac{2n}{3},\]
contradicting $|E(H)|>\frac{3n}{4}$.

Hence, according to $(i)$ and $(ii)$, for $\forall x\in B\subset V(H)$, the degree of vertex $x$ in $H$ is at most 2.  \hfill $\square$
\vspace{2mm}

{\raggedright \bf {Claim 3.3.}}\ \textit{For $\forall x\in V(H)\setminus (A\cup B)$, the degree of vertex $x$ in $H$ is at most 2.}

\vspace{2mm}
{\raggedright \bf {The proof of Claim 3.3.}}
For $\forall x\in V(H)\setminus (A\cup B)$, since $H$ is connected, there exists a path connecting $x$ to some vertex in $B$. Denote this path by $P_k$. If $k\geq 3$, then $P_5$ must exist in $H$, a contradiction. If $k=2$, write $P_k=xe_5ye_6z$ with $z\in B$. If $|e_6\cap B|=1$, then $P_5$ must exist in $H$, a contradiction. If $|e_6\cap B|=2$, let $e_6\cap B=\{x_2,x_6\}$. Then
\[e_5, \qquad e_1, \qquad e_6, \qquad e_3, \qquad e_4
\]
form a copy of $H_3$, by $(i)$ in the proof of Claim 3.2, we have $d(x)\leq 2$. If $k=1$, let $P_k=e_5$. If $|e_5\cap B|=2$, and let $e_5\cap B=\{x_2,x_6\}$. Then
\[x_1e_1x_2e_5x_6e_3x_7e_4x_1
\]
form a $C_4$, by Claim 3.2, we have $d(x)\leq 2$. If $|e_5\cap B|=1$, let $e_5\cap B=\{x_2\}$. Then
\[e_5, \qquad e_1, \qquad e_2, \qquad e_3, \qquad e_4
\]
form a copy of $H_3$, by $(i)$ in the proof of Claim 3.2, we have $d(x)\leq 2$. For $\forall x\in V(H)\setminus (A\cup B)$, the degree of vertex $x$ in $H$ is at most 2.  \hfill $\square$
\vspace{2mm}

Hence, according to Claim 3.1-3.3, $\forall x\in V(H)$, $d(x)\leq 2$. Then
\[|E(H)|=\frac{1}{3}\sum_{x\in V(H)}d(x)\leq \frac{2n}{3},\]
contradicting $|E(H)|>\frac{3n}{4}$. Therefore, the longest cycle in $H$ cannot be $C_4$.

\vspace{2mm}
{\raggedright \bf {Case 3.2.\ When the longest cycle in $H$ is $C_5$.}}
\vspace{2mm}

Fix a $C_5$
\[e_1=x_1x_2x_3, \qquad
e_2=x_3x_4x_5, \qquad
e_3=x_5x_6x_7, \qquad
e_4=x_7x_8x_9, \qquad
e_5=x_9x_{10}x_1.
\]
Let $C=\{x_1,x_3,x_5,x_7,x_9\}$ and $D=\{x_2,x_4,x_6,x_8,x_{10}\}$. We first prove the following two Claims 3.4-3.5.

\vspace{2mm}
{\raggedright \bf {Claim 3.4.}}\ \textit{For any $x_i\in C$, we have $d(x_i)\leq 3$. Furthermore, let $f$ be the third edge incident to $x_i$, then $f$ must be incident to $x_j$ with $j\in \{2,4,6,8,10\}$ and $|j-i|=5$. Moreover, if $x_t,x_s\in C$ and $f_1,f_2$ be two edges incident to $x_t,x_s$, respectively. Then $f_1\cap f_2=\emptyset$.}

\vspace{2mm}
{\raggedright \bf {The proof of Claim 3.4.}}
Without loss of generality, suppose $x_1 \in C$ and let $e'$ be the third edge incident to $x_1$ in $C_5$. Since $H$ is linear hypergraph, $e'$ can not be incident to $x_2$, $x_3$, $x_9$ or $x_{10}$. If $e'$ is not incident to any of the remaining vertices in $C_5$, then $e'e_1e_2e_3e_4$ form a $P_5$, a contradiction. If $e'$ is incident to $x_4$, $x_5$, $x_7$ or $x_8$, then a $C_3$ is formed, a contradiction. Therefore, $e'$ must be incident to $x_6$. Hence, if $d(x_1)\geq 4$, then there exists an edge incident to \(x_1\) which, together with edges in $E(C_5)$, forms a \(P_5\), a contradiction. Meanwhile, we observe that $6\in \{2,4,6,8,10\}$ and $|6-1|=5$. Furthermore, for any $x_i\in C$, let $f$ be third edge incident to $x_i$, then $f$ must be incident to $x_j$ with $j\in \{2,4,6,8,10\}$ and $|j-i|=5$.

Moreover, without loss of generality, let $t=1$ and $f_1=x_1x_6x_{11}$. If $f_1\cap f_2\neq \emptyset$, then $f_1\cap f_2=\{x_{11}\}$. However, a $C_3$ must be formed, a contradiction.  \hfill $\square$
\vspace{2mm}

{\raggedright \bf {Claim 3.5.}}\ \textit{For any $x_i\in D$, we have $d(x_i)\leq 3$. Furthermore, let $f$ be another edge incident to $x_i$, then $f$ must be incident to $x_{j-1}$, $x_j$ or $x_{j+1}$ with $j\in \{1,3,5,7,9\}$ and $|j-i|=5$(if $j=1$, let $x_{j-1}=x_0=x_{10}$).}

\vspace{2mm}
{\raggedright \bf {The proof of Claim 3.5.}}
Without loss of generality, suppose $x_2 \in D$ and let $e'$ be another edge incident to $x_2$ in $C_5$. Since $H$ is linear hypergraph, $e'$ can not be incident to $x_1$ or $x_{3}$. If $e'$ is not incident to any of the remaining vertices in $C_5$, then $e'e_1e_2e_3e_4$ form a $P_5$, a contradiction. If $e'$ is incident to $x_4$, $x_5$, $x_9$ or $x_{10}$, then a $C_3$ is formed, a contradiction. Therefore, $e'$ must be incident to $x_6$, $x_7$ or $x_8$. Hence, if $d(x_2)\geq 4$, let $f_1,f_2,f_3$ be three additional edges incident to $x_2$. We conclude that $f_1,f_2,f_3$ are incident to $x_6,x_7,x_8$, respectively. However, a $C_3$ must be formed, a contradiction. Meanwhile, we observe that $7\in \{1,3,5,7,9\}$ and $|7-2|=5$. Furthermore, for any $x_i\in D$, let $f$ be another edge incident to $x_i$, then $f$ must be incident to $x_{j-1}$, $x_j$ or $x_{j+1}$ with $j\in \{1,3,5,7,9\}$ and $|j-i|=5$.  \hfill $\square$

By Claim 3.4 and Claim 3.5, we have $d(x)\leq 3$ for any vertex $x\in C\cup D$ in $C_5$. We now examine how many vertices in $C$ can have degree 3. In each subcase below, we will arrive at
\[|E(H)|=\frac{1}{3}\sum_{x\in V(H)}d(x)\leq \frac{2n}{3}+O(1),\]
contradicting the lower bound $|E(H)|>\frac{3n}{4}$. By the symmetry of $C_5$, we distinguish three following Subcases 3.2.1-3.2.3.

\vspace{2mm}
{\raggedright \bf {Subcase 3.2.1.}}\ \textit{When there exists precisely one vertex in $C$ with degree 3.}
\vspace{2mm}

By Claim 3.4, without loss of generality, take $x_1\in C$ and let $e_6=x_1x_6x_{11}$. Define $H_7$ by adding $e_6$ to $C_5$. In Subcase 3.2.1, we first prove the following Claim 3.6.

\vspace{2mm}
{\raggedright \bf {Claim 3.6.}}\ \textit{In $H_7$, for $\forall x\in D\subset V(H)$, the degree of vertex $x$ in $H$ is at most 2.}
\vspace{2mm}

{\raggedright \bf {The proof of Claim 3.6.}}
Take $x_2\in D$. Suppose $d(x_2)\geq 2$, and let $e_7'$ be the second edge incident to $x_2$ in $H_7$. If $e_7'$ is incident to $x_6$ or $x_{11}$, then a $C_3$ is formed, a contradiction. If $e_7'$ is incident to $x_7$, then the number of the vertices of degree 3 in $C$ equals 2, contradicting the assumption. Therefore, by Claim 3.5, $e_7'$ must be incident to $x_8$. Consequently, we conclude $d(x_2)\leq 2$. Similarly, we also conclude $d(x_{10})\leq 2$. Take $x_6\in D$. By Claim 3.5, the edge incident to $x_6$ must be incident to $x_2$ or $x_{10}$. However, a $C_3$ must be formed, a contradiction. Hence, $d(x_6)=2$. Take $x_4\in D$, suppose $d(x_4)=3$, let $e_7$ and $e_8$ be two edges incident to $x_4$ in $H_7$. By Claim 3.5, we conclude that each of $e_7$ and $e_8$ must be incident either to $x_8$ or to $x_{10}$. Without loss of generality, let $e_7=x_4x_{10}x_{12}$. If $e_8=x_4x_8x_{13}$, then
\[x_3e_1x_1e_6x_6e_3x_7e_4x_8e_8x_4\]
form $P_5$, a contradiction. If $e_8=x_4x_8x_{11}$. Define $H_8$ by adding $e_7$ and $e_8$ to $H_7$. Obviously,
\[x_1e_1x_3e_2x_4e_8x_8e_4x_9e_5x_1\]
form a new $C_5$, denoted by $C_5'$. Let
\[C(C_5')=\{x_1,x_3,x_4,x_8,x_9\}.\]
There exist precisely two vertices in $C(C_5')$ with degree 3, this contradicts assumption. Consequently, we conclude $d(x_4)\leq 2$. By the same argument, we also conclude $d(x_8)\leq 2$. Hence, for $\forall x\in D$, $d(x)\leq 2$.   \hfill $\square$

In $H_7$, suppose $d(x_{11})\geq 2$, and let $e_7$ be the second edge incident to $x_{11}$. Since $H$ is linear hypergraph, $e_7$ can not be incident to $x_1$ or $x_6$. If $e_7$ is incident to $x_2$, $x_3$, $x_5$, $x_7$, $x_9$ or $x_{10}$, then a $C_3$ is formed, a contradiction. If $e_7$ is incident to exactly one vertex in $x_4$ and $x_8$, then a $P_5$ is formed, a contradiction. And if $e_7$ is incident to both $x_4$ and $x_8$, then
\[x_1e_1x_3e_2x_4e_7x_8e_4x_9e_5x_1\]
form a new $C_5$. Consequently, we conclude $d(x_{11})\leq 2$ by Claim 3.6. If $e_7$ is not incident to any of the remaining vertices in $H_7$. Let $e_7=x_{11}x_{12}x_{13}$ and $d(x_{12})=d(x_{13})=1$, then $H-\{x_{12},x_{13}\}$ is smaller counterexample than $H$. Without loss of generality, let $d(x_{12})\geq 2$, then $H$ must contain a $P_5$ or a $C_3$, a contradiction. By the same argument, for $\forall x\in V(H)\setminus (C\cup D\cup \{x_{11}\})$, let $d(x)\geq 2$, then $H$ must contain a $P_5$ or a $C_3$, a contradiction. Consequently, $\forall x\in V(H)\setminus (C\cup D)$, $d(x)\leq 2$.

Hence, according to above analysis, we conclude $d(x_1)=3$ and $d(x)\leq 2$ for $\forall x\in V(H)\setminus \{x_1\}$. Thus,
\[|E(H)|=\frac{1}{3}\sum_{x\in V(H)}d(x)\leq \frac{2(n-1)+3}{3}=\frac{2n}{3}+\frac{1}{3},\]
contradicting $|E(H)|>\frac{3n}{4}$.

\vspace{2mm}
{\raggedright \bf {Subcase 3.2.2.}}\ \textit{When there exist precisely two vertices in $C$ with degree 3.}
\vspace{2mm}

In Subcase 3.2.2, we only deal with two possibilities up to isomorphism: $(1)$ and $(2)$.

\vspace{2mm}
{\raggedright \bf {$(1)$}}\ \textit{When $d(x_1)=d(x_3)=3$, by Claim 3.4, let $e_6=x_1x_6x_{11}$ and $e_7=x_3x_8x_{12}$. Define $H_9$ by adding $e_6$ and $e_7$ to $C_5$.}
\vspace{2mm}

In $H_9$, $x_5e_2x_3e_7x_8e_4x_9e_5x_1e_6x_6$ form a $P_5$, a contradiction.

\vspace{2mm}
{\raggedright \bf {$(2)$}}\ \textit{When $d(x_1)=d(x_5)=3$, by Claim 3.4, let $e_6=x_1x_6x_{11}$ and $e_7=x_5x_{12}x_{10}$. Define $H_{10}$ by adding $e_6$ and $e_7$ to $C_5$.}
\vspace{2mm}

In $H_{10}$, we have $d(x_6)=d(x_{10})=2$. Suppose $d(x_{11})\geq 2$, and let $e'$ be the second edge incident to $x_{11}$. Since $H$ is a linear hypergraph, $e'$ can not be incident to $x_1$ or $x_6$. If $e'$ is not incident to any of the remaining vertices in $H_{10}$, then $e'e_6e_1e_2e_7$ form a $P_5$, a contradiction. If $e'$ is incident to $x_2$, $x_3$, $x_5$, $x_7$, $x_{9}$ or $x_{10}$, then a $C_3$ is formed, a contradiction. Hence, $e'$ must be incident to $x_4$, $x_8$ or $x_{12}$. If $|e'\cap V(C_5)|\neq 1$, then a $P_5$ is formed. Therefore, either $e'=x_4x_8x_{11}$ or $e'$ is only incident to $x_{12}$. If $d(x_{11})\geq 3$, let $f_1,f_2$ be two additional edges incident to $x_{11}$. Without loss of generality, $f_1=x_4x_8x_{11}$ and $x_{12}\in f_2$. However,
\[f_2, \qquad f_1, \qquad e_2, \qquad e_1, \qquad e_5
\]
form a $P_5$, a contradiction. Hence, we conclude $d(x_{11})\leq 2$. Similarly, we also conclude $d(x_{12})\leq 2$. Suppose $d(x_2)\geq 2$, and let $e_8$ be the second edge incident to $x_2$. Since $H$ is a linear hypergraph, $e_8$ can not be incident to $x_1$ or $x_3$. If $e_8$ is not incident to any of the remaining vertices in $H_{10}$, then $e_8e_1e_2e_3e_4$ form a $P_5$, a contradiction. If $e_8$ is incident to $x_4$, $x_5$, $x_6$, $x_9$, $x_{10}$ or $x_{11}$, then a $C_3$ is formed, a contradiction. If $e_8$ is incident to $x_7$, then the number of the vertices of degree 3 in $C$ equals 3, leading to another contradiction. Hence, $e_8$ must be incident to $x_8$ and $x_{12}\in e_8$, otherwise
\[x_7e_4x_8e_8x_2e_1x_3e_2x_5e_7x_{10}\]
form $P_5$, a contradiction. Consequently, we conclude $d(x_2)\leq 2$. Similarly, if $d(x_4)\geq 2$. Let $e_9$ be the second edge incident to $x_4$. It is necessary that $e_9$ must be incident to $x_8$ and $x_{11}\in e_8$. Consequently, we also conclude $d(x_4)\leq 2$. Define $H_{11}$ by adding $e_8=x_2x_8x_{12}$ and $e_9=x_4x_8x_{11}$ to $H_{10}$. First, let $d(x_2)=d(x_4)=2$. At this point, every vertex in $H_{11}$ attains its maximum possible degree; no edge can be added to $H_{11}$ to increase the degree of any vertex. Hence $H\cong H_{11} \cong H^\ast$. This implies that
\[|E(H)|=9=\frac{3\times 12}{4},\]
contradicting
\[|E(H)|>\frac{3n}{4}.\]
Second, without loss of generality, let $d(x_2)=1$ and $d(x_4)=2$, then for $\forall x\in D$, $d(x)\leq 2$. Furthermore, for $\forall x\in V(H)\setminus (C\cup D)$, $d(x)\leq 2$. Consequently, we conclude that $d(x_1)=d(x_5)=3$ and $d(x)\leq 2$ for $\forall x\in V(H)\setminus \{x_1,x_5\}$. This implies that
\[|E(H)|=\frac{1}{3}\sum_{x\in V(H)}d(x)\leq \frac{2(n-2)+6}{3}=\frac{2n}{3}+\frac{2}{3},\]
contradicting $|E(H)|>\frac{3n}{4}$. Third, let $d(x_2)=d(x_4)=1$. We also conclude that $d(x_1)=d(x_5)=3$ and $d(x)\leq 2$ for $\forall x\in V(H)\setminus \{x_1,x_5\}$. This implies that
\[|E(H)|=\frac{1}{3}\sum_{x\in V(H)}d(x)\leq \frac{2(n-2)+6}{3}=\frac{2n}{3}+\frac{2}{3},\]
contradicting $|E(H)|>\frac{3n}{4}$.

\vspace{2mm}
{\raggedright \bf {Subcase 3.2.3.}}\ \textit{When there exist at least three vertices in $C$ with degree 3.}
\vspace{2mm}

Since there exist at least three vertices in $C$ with degree 3, $H_9$ must be contained in Subcase 3.2.3. By $(1)$ of Subcase 3.2.2, a $P_5$ must be formed, a contradiction.

Hence, according to Subcases 3.2.1-3.2.3, there exists no vertex in $C$ with degree 3, that is, for $\forall x\in C$, $d(x)=2$.

In $C_5$, without loss of generality, take $x_2\in D$ and let $d(x_2)=3$. By Claim 3.5, suppose that $e_6=x_2x_6x_{11}$ and $e_7=x_2x_8x_{12}$. At this point,
\[x_1e_1x_2e_6x_6e_3x_7e_4x_9e_5x_1\]
form a $C_5$ and $d(x_2)=3$, according to proofs of Case 3.2.1-3.2.3, we have $d(x_2)\leq 2$, contradicting that $d(x_2)=3$. Hence, for $\forall x\in D$, $d(x)\leq 2$. Furthermore, for $\forall x\in V(H)\setminus (C\cup D)$, $d(x)\leq 2$. Consequently, we conclude $d(x)\leq 2$ for $\forall x\in V(H)$. This implies that \[|E(H)|=\frac{1}{3}\sum_{x\in V(H)}d(x)\leq \frac{2n}{3},\]
contradicting $|E(H)|>\frac{3n}{4}$.  Therefore, the longest cycle in $H$ cannot be $C_5$.

According to Case 3.1 and Case 3.2, $H$ contains no cycle, which contradicts the assumption of $H$. Therefore,
\[ex_3^{lin}(n,\{C_3,P_5\})\leq \frac{3n}{4}.\]

Next, since $|V(H^\ast)|=12$ and $|E(H^\ast)|=9$, satisfying $\frac{|E(H^\ast)|}{|V(H^\ast)|}=\frac{3}{4}$. Consequently, when $n\equiv 0 \pmod {12}$, a disjoint union of $H^\ast$ is one such extremal 3-graph achieving the upper bound.

\end{proof}

\section{Proof of Theorem 2.2.}

\begin{proof}
Let $H$ be a minimal counterexample, i.e.,a $\{C_3,P_4'\}$-free linear 3-graph on $n$ vertices with $|E(H)|>\frac{2n}{3}$. Moreover, $H$ is connected. If not, some connected component of $H$ would serve as a counterexample, which contradicts the minimality of $H$. Since $|E(H)|>\frac{2n}{3}>\frac{n-1}{2}$ and $H$ is $\{C_3,P_4'\}$-free, $H$ must contain cycle $C_{n(n\geq 4)}$. For $n\le 7$, $H$ cannot contain $C_4$. Thus we only discuss the case $n\ge 8$. In what follows, we prove the result by cases according to the length of longest cycle in $H$.

\vspace{2mm}
{\raggedright \bf {Case 4.1.\ When the longest cycle in $H$ is $C_4$.}}
\vspace{2mm}

Fix a $C_4$
\[e_1=x_1x_2x_3, \qquad
e_2=x_3x_4x_5, \qquad
e_3=x_5x_6x_7, \qquad
e_4=x_7x_8x_1.
\]

Let $A=\{x_1,x_3,x_5,x_7\}$ and $B=\{x_2,x_4,x_6,x_8\}$. We will prove that all vertices in $H$ have degree at most 2, which will contradict $|E(H)|>\frac{2n}{3}$. This is established in Claims 4.1-4.3.

\vspace{2mm}
{\raggedright \bf {Claim 4.1.}}\ \textit{For $\forall x\in A\subset V(H)$, the degree of vertex $x$ in $H$ is equal to 2.}
\vspace{2mm}

{\raggedright \bf {The proof of Claim 4.1.}}
Take $x_1\in A$. It suffices to prove that $d(x_1)=2$. Suppose $d(x_1)\geq 3$, and let $e_5$ be third edge incident to $x_1$ in $C_4$. Obviously, $e_5$ cannot be incident to $x_2$, $x_3$, $x_4$, $x_5$, $x_6$, $x_7$ or $x_8$. Therefore, let $e_5=x_1x_9x_{10}$, and define $H_1$(for the convenience of readers, all Figures used in this section are collected in Appendix $\mathrm{II}$) by adding $e_5$ to $C_4$. We claim that at least one vertex among $x_9$ and $x_{10}$ has degree at least 2, otherwise let $d(x_9)=d(x_{10})=1$, then
\[
|E(H-\{x_9,x_{10}\})|=|E(H)|-1>\frac{2n}{3}-1>\frac{2(n-2)}{3}.
\]
Therefore, $H-\{x_9,x_{10}\}$ is smaller counterexample than $H$. Without loss of generality, let $d(x_9)\geq 2$, and let $e_6$ be the second edge incident to $x_9$ in $H_1$. If $e_6$ is not incident to any of the remaining vertices in $H_1$, then a $P_4'$ is formed, a contradiction. If $e_6$ is incident to $x_2$, $x_3$, $x_7$ or $x_8$, then a $C_3$ is formed, a contradiction. Similarly, $e_6$ is not incident to both $x_4$ and $x_6$, otherwise a $C_3$ is formed. But if $e_6$ is incident either to $x_4$ or to $x_6$, then $C_5$ appears, contradicting the assumption. Therefore, $d(x_9)= 2$ and $e_6$ must be incident to $x_5$.

Let $e_6=x_9x_5x_{11}$, and define $H_2$ by adding $e_6$ to $H_1$. Similarly, we can conclude that $d(x_{10})=d(x_{11})=1$, then
\[
|E(H-\{x_9,x_{10},x_{11}\})|=|E(H)|-2>\frac{2n}{3}-2=\frac{2(n-3)}{3}.
\]
Therefore, $H-\{x_9,x_{10},x_{11}\}$ is smaller counterexample than $H$.

Hence, for $\forall x\in A\subset V(H)$, the degree of vertex $x$ in $H$ is equal to 2.  \hfill $\square$
\vspace{2mm}

{\raggedright \bf {Claim 4.2.}}\ \textit{For $\forall x\in B\subset V(H)$, the degree of vertex $x$ in $H$ is at most 2.}
\vspace{2mm}

{\raggedright \bf {The proof of Claim 4.2.}}
Take $x_2\in B$. It suffices to prove that $d(x_2)\leq 2$. Assume $d(x_2)\geq 2$, and let $e_5$ be the second edge incident to $x_2$ in $C_4$. We consider two cases: $(i)$ and $(ii)$.

\vspace{2mm}
{\raggedright \bf {$(i)$}}\ \textit{Let $e_5=x_2x_9x_{10}$, and define $H_3$ by adding $e_5$ to $C_4$.}
\vspace{2mm}

Similarly, we claim that at least one vertex among $x_9$ and $x_{10}$ has degree at least 2 in $H_3$, otherwise let $d(x_9)=d(x_{10})=1$, then $H-\{x_9,x_{10}\}$ is smaller counterexample than $H$. Without loss of generality, suppose $d(x_9)\geq 2$, and let $e_6$ be the second edge incident to $x_9$ in $H_3$. By the same argument, we conclude that $e_6$ can not be incident to $x_1$, $x_2$, $x_3$, $x_5$, $x_6$, $x_7$ or $x_{10}$.

If $e_6$ is incident to both $x_4$ and $x_8$. Let $e_6=x_9x_4x_8$, and define $H_4$ by adding $e_6$ to $H_3$. Since
\[x_2e_1x_3e_2x_4e_6x_9e_5x_2
\]
form a new $C_4$. According to Claim 4.1, $d(x_2)=d(x_3)=d(x_4)=d(x_9)=2$. Similarly, for $\forall x\in V(H_4)\setminus \{x_6,x_{10}\}$, we have $d(x)=2$. Assume $d(x_{10})\geq 2$, and let $e_7$ be the second edge incident to $x_{10}$ in $H_4$. Then $e_7$ must be not incident to any of the remaining vertices in $H_4$. Let $e_7=x_{10}x_{11}x_{12}$, and define $H_5$ by adding $e_7$ to $H_4$. Similarly, at least one vertex among $x_{11}$ and $x_{12}$ has degree at least 2. Without loss of generality, let $d(x_{11})\geq 2$. There exists an edge $e_8$ incident to $x_{11}$. Similarly, $e_8$ must be not incident to any of the remaining vertices in $H_5$. Hence, we conclude $d(x_{10})\leq 2$, otherwise the third edge incident to $x_{10}$ with $e_8$, $e_7$, $e_5$ and $e_1$ form a $P_4'$, a contradiction. By the same argument, we can conclude that $d(x)\leq 2$ for any vertex $x\in V(H)$. Then
\[|E(H)|=\frac{1}{3}\sum_{x\in V(H)}d(x)\leq \frac{2n}{3},\]
contradicting $|E(H)|>\frac{2n}{3}$.

If $e_6$ is incident to exactly one vertex among $x_4$ and $x_8$, without loss of generality, we assume $e_6$ is incident to $x_4$, and let $e_6=x_9x_4x_{11}$. Define $H_6$ by adding $e_6$ to $H_3$. According to Claim 4.1, for $\forall x\in V(H_6)\setminus \{x_{6},x_8,x_{10},x_{11}\}$, we have $d(x)=2$. Without loss of generality, assume $d(x_{10})\geq 2$, and let $e_7$ be second edge incident to $x_{10}$ in $H_6$. Similarly, if $e_7$ is incident to exactly one vertex among $x_4$ and $x_8$. When $e_7$ is incident to $x_8$, then
\[x_2e_5x_9e_6x_4e_2x_5e_3x_7e_4x_8e_7x_2
\]
form a new $C_6$, a contradiction. When $e_7$ is incident to $x_4$ or $x_{11}$, then $e_5e_7e_6$ form a $C_3$, a contradiction. Hence, $e_7$ must be not incident to any of the remaining vertices in $H_6$. By the same argument, we have $d(x_{10})\leq 2$, otherwise a $P_4'$ must be formed, a contradiction. In this case, we also conclude that $d(x)\leq 2$ for any vertex $x\in V(H)$. Then
\[|E(H)|=\frac{1}{3}\sum_{x\in V(H)}d(x)\leq \frac{2n}{3},\]
contradicting $|E(H)|>\frac{2n}{3}$. Consequently, $e_6$ must be not incident to any of the remaining vertices in $H_3$.

Let $e_6=x_9x_{11}x_{12}$, and define $H_7$ by adding $e_6$ to $H_3$. We conclude that $d(x_2)\leq 2$, otherwise the third edge incident to $x_2$ with $e_6$, $e_5$, $e_1$ and $e_2$ form a $P_4'$, a contradiction. Furthermore, $d(x)\leq 2$ for $\forall x\in B$. Similarly, at least one vertex among $x_{11}$ and $x_{12}$ has degree at least 2. Without loss of generality, let $d(x_{11})\geq 2$. There exists an edge $e_7$ incident to $x_{11}$. Similarly, $e_7$ must be not incident to any of the remaining vertices in $H_7$. Hence, we conclude $d(x_9)\leq 2$, otherwise the third edge incident to $x_9$ with $e_7$, $e_6$, $e_5$ and $e_1$ form a $P_4'$, a contradiction. Furthermore, $d(x)\leq 2$ for any $x\in V(H)\setminus (A\cup B)$. Consequently, we conclude that $d(x)\leq 2$ for any vertex $x\in V(H)$. This implies that
\[|E(H)|=\frac{1}{3}\sum_{x\in V(H)}d(x)\leq \frac{2n}{3},\]
contradicting $|E(H)|>\frac{2n}{3}$.

\vspace{2mm}
{\raggedright \bf {$(ii)$}}\ \textit{Let $e_5=x_2x_9x_6$, and define $H_8$ by adding $e_5$ to $C_4$.}
\vspace{2mm}

In $H_8$, since
\[x_2e_1x_3e_2x_5e_3x_6e_5x_2\]
form a new $C_4$, according to Claim 4.1, $d(x_2)\leq 2$. By the same argument, we also conclude that $d(x)\leq 2$ for any vertex $x\in V(H)$. Then
\[|E(H)|=\frac{1}{3}\sum_{x\in V(H)}d(x)\leq \frac{2n}{3},\]
contradicting $|E(H)|>\frac{2n}{3}$.

Hence, according to $(i)$ and $(ii)$, For $\forall x\in B\subset V(H)$, the degree of vertex $x$ in $H$ is at most 2.   \hfill  $\square$
\vspace{2mm}

{\raggedright \bf {Claim 4.3.}}\ \textit{For $\forall x\in V(H)\setminus (A\cup B)$, the degree of vertex $x$ in $H$ is at most 2.}

{\raggedright \bf {The proof of Claim 4.3.}}
For $\forall x\in V(H)\setminus (A\cup B)$, suppose for contradiction that $d(x)\geq 3$. Let $f_1,f_2,f_3$ be three edges incident to $x$ and $g_1,g_2$ be two edges incident to $f_1,f_2$, respectively. We have $g_1\cap(f_2\cup f_3)=\emptyset$ and $g_2\cap(f_1\cup f_3)=\emptyset$, otherwise a $C_3$ must be formed. Furthermore, if $g_1\cap g_2 = \emptyset$, then
\[f_1, \qquad f_2, \qquad f_3, \qquad g_1, \qquad g_2
\]
form a $P_4'$, a contradiction. Therefore, $g_1\cap g_2 \neq \emptyset$ and
\[f_1, \qquad f_2, \qquad g_1, \qquad g_2
\]
form a new $C_4$. By Claim 4.1, we have $d(x)\leq 2$, contradicting assumption that $d(x)\geq 3$. Hence, For $\forall x\in V(H)\setminus (A\cup B)$, the degree of vertex $x$ in $H$ is at most 2.   \hfill  $\square$
\vspace{2mm}

Hence, according to Claims 4.1-4.3, $\forall x\in V(H)$, $d(x)\leq 2$. Thus,
\[|E(H)|=\frac{1}{3}\sum_{x\in V(H)}d(x)\leq \frac{2n}{3},\]
contradicting $|E(H)|>\frac{2n}{3}$. Therefore, the longest cycle in $H$ cannot be $C_4$.

\vspace{2mm}
{\raggedright \bf {Case 4.2.\ When the longest cycle in $H$ is $C_{k(k\geq 5)}$.}}
\vspace{2mm}

Fix a $C_{k(k\geq 5)}$
\[
\begin{aligned}
e_1&=x_1x_2x_3,
&e_2&=x_3x_4x_5,
&e_3=x_5x_6x_7,\qquad
&\cdots \\
e_{k-1}&=x_{2k-3}x_{2k-2}x_{2k-1},
&e_k&=x_{2k}x_{2k-1}x_1.
\end{aligned}
\]

Let $C=\{x_1,x_3,\cdots,x_{2k-1}\}$ and $D=\{x_2,x_4,\cdots,x_{2k}\}$. We will prove that all vertices in $H$ have degree at most 2, which will contradict $|E(H)|>\frac{2n}{3}$.

Without loss of generality, take $x_1\in C$. Suppose $d(x_1)\geq 3$, and let $e'$ be the third edge incident to $x_2$ in $C_{k(k\geq 5)}$. Since $H$ is linear, $e'$ can not be incident to $x_2$, $x_3$, $x_{2k-1}$ or $x_{2k}$. If $e'$ is incident to $x_4$, $x_5$, $x_{2k-3}$ or $x_{2k-2}$, then a $C_3$ is formed, a contradiction. Otherwise, a $P_4'$ is formed, which also causes a contradiction. Hence, $d(x)=2$ for any vertex $x\in C$.

Without loss of generality, take $x_2\in D$. Suppose $d(x_2)\geq 2$, and let $e'$ be the second edge incident to $x_2$ in $C_{k(k\geq 5)}$. Since $H$ is linear, $e'$ can not be incident to $x_1$ or $x_3$. If $e'$ is incident to $x_4$, $x_5$, $x_{2k-1}$ or $x_{2k}$, then a $C_3$ is formed, a contradiction. If $e'$ is incident to some vertex of $D$ excluding $x_2$, without loss of generality, let $x_{2k-2}\in e'$, then
\[x_{2k-1}e_{k-1}x_{2k-2}e'x_2e_1x_3e_2x_5\]
form $P_4$. Then $d(x_2)\leq 2$, otherwise $P_4'$ must be formed, a contradiction. Consequently, $e'$ must be not incident to any of the remaining vertices in $C_{k(k\geq 5)}$.

Let $e'=x_2x_2'x_2^\ast$, and define $H_9$ by adding $e'$ to $C_{k(k\geq 5)}$. Similarly, at least one vertex among $x_2'$ and $x_2^\ast$ has degree at least 2. Without loss of generality, assume $d(x_2')\geq 2$, and let $e''$ be incident to $x_2'$ in $H_9$. By the same argument, $e''$ must be not incident to any of the remaining vertices in $H_9$. We conclude $d(x_2)\leq 2$, otherwise the third edge incident to $x_2$ with $e_1$, $e_2$, $e'$ and $e''$ form a $P_4'$, a contradiction. Furthermore, $d(x)\leq 2$ for any $x\in D$. For any $x\in V(H)\setminus (C\cup D)$, there exists a path connecting $x$ to some vertex in $D$. By the same argument, we also conclude $d(x_2')\leq 2$, which implies that $d(x)\leq 2$ for $\forall x\in V(H)\setminus (C\cup D)$. Consequently, we conclude that $d(x)\leq 2$ for any vertex $x\in V(H)$. This implies that
\[|E(H)|=\frac{1}{3}\sum_{x\in V(H)}d(x)\leq \frac{2n}{3},\]
contradicting $|E(H)|>\frac{2n}{3}$.

Hence, according to Case 4.1 and Case 4.2, $H$ contains no cycle, which contradicts the assumption of $H$. Therefore,
\[ex_3^{lin}(n,\{C_3,P_4'\})\leq \frac{2n}{3}.\]

Next, since $|V(H'|=9$ and $|E(H'|=6$, satisfying $\frac{|E(H')|}{|V(H')|}=\frac{2}{3}$. Consequently, when $n\equiv 0 \pmod {9}$, a disjoint union of $H'$ is one such extremal 3-graph achieving the upper bound.

\end{proof}

\section{Conclusion}

\noindent

In this paper, we established a sharp upper bound for the linear Tur\'{a}n number of $\{C_3,P_5\}$, that is $ex_3^{lin}(n,\{C_3,P_5\})\leq \frac{3n}{4}$, and characterized the extremal hypergraph $H^\ast$ as the unique hypergraph attaining the equality in 3-graph. Naturally, we will further consider the linear Tur\'{a}n number of $\{C_3,P_5\}$ in $r$-graph. By appending $r-3$ distinct vertices to each edge of $H^\ast$, we construct an $r$-graph $H^\ast_r$, in which $|V(H^\ast_r)|=9r-15$ and $|E(H^\ast_r)|=9$. The method for determining the Tur\'{a}n number of $\{C_3,P_5\}$ in 3-graph provides a feasible framework for investigating the Tur\'{a}n number of $\{C_3,P_5\}$ in $r$-graph. Furthermore, we conjecture that hypergraph $H^\ast_r$ is the extremal hypergraph of the Tur\'{a}n number of $\{C_3,P_5\}$ in $r$-graph. Therefore, we propose the following conjecture.

\vspace{2mm}
{\raggedright \bf {Conjecture 5.1.}}\ \textit{For $n\geq 5r-4$, $ex_r^{lin}(n,\{C_3,P_5\})\leq \frac{3n}{3r-5}$. Equality holds if and only if the linear r-uniform hypergraph is also the union of disjoint $H^\ast_r$}
\vspace{2mm}

In addition, we established a sharp upper bound for the linear Tur\'{a}n number of $\{C_3,P_4'\}$ in 3-graph, that is $ex_3^{lin}(n,\{C_3,P_4'\})\leq \frac{2n}{3}$. Naturally, we will further consider what new results can be obtained by adding a pendant edge to remaining vertices of $P_4$. Let
\[e_1=x_1x_2x_3, \qquad e_2=x_3x_4x_5,\qquad e_3=x_5x_6x_7, \qquad e_4=x_7x_8x_9\]
be a $P_4$. Define $P_4''$ by adding $e_5=x_3x_{10}x_{11}$ to $P_4$. When applying the same method to the linear Tur\'{a}n number of $\{C_3,P_4''\}$, we encounter certain difficulties. However, we observe that the extremal hypergraph $H^\ast$ still contains no $P_4''$, hence we conjecture $H^\ast$ is also the extremal hypergraph of the linear Tur\'{a}n number of $\{C_3,P_4''\}$ in 3-graph. Therefore, we propose the following conjecture.

\vspace{2mm}
{\raggedright \bf {Conjecture 5.2.}}\ \textit{For $n\geq 11$, $ex_3^{lin}(n,\{C_3,P_4''\})\leq \frac{3n}{4}$. Equality holds if and only if the linear 3-uniform hypergraph is also the union of disjoint $H^\ast$.}

\clearpage
\vspace{2mm}
{\raggedright \bf {Appendix $\mathrm{I}$}}
\vspace{2mm}

\vspace{2mm}
{\raggedright \bf {Figures and explanations for Section 3}}
\vspace{2mm}

This appendix supplies all figures and detailed proofs for Section 3.
\begin{figure}[!hbpt]
\begin{center}
\includegraphics[scale=0.6]{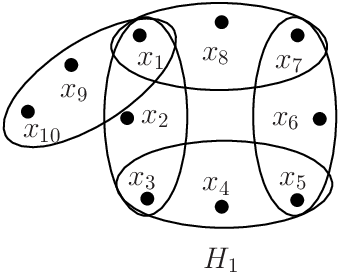}\hspace{20pt}
\includegraphics[scale=0.6]{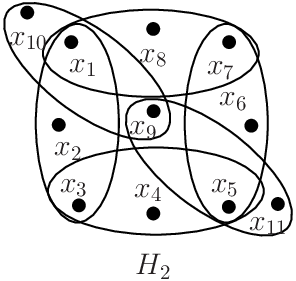}\hspace{20pt}
\includegraphics[scale=0.6]{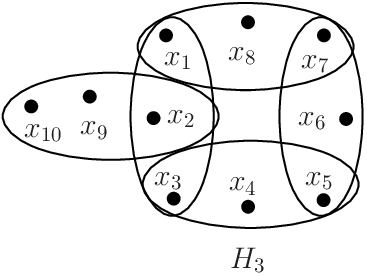}\hspace{20pt}\\
\includegraphics[scale=0.6]{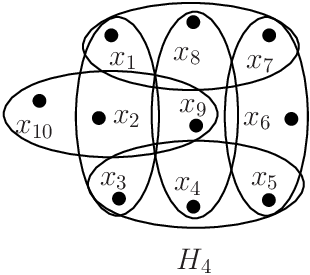}\hspace{20pt}
\includegraphics[scale=0.6]{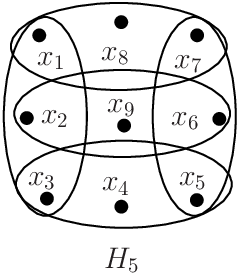}\hspace{20pt}
\includegraphics[scale=0.6]{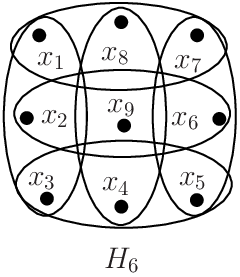}\hspace{20pt}\\
\includegraphics[scale=0.6]{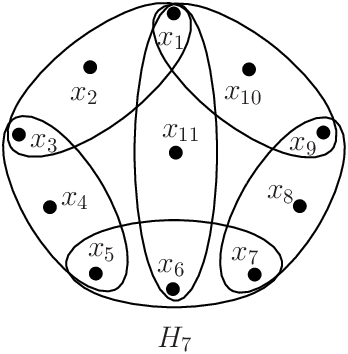}\hspace{20pt}
\includegraphics[scale=0.6]{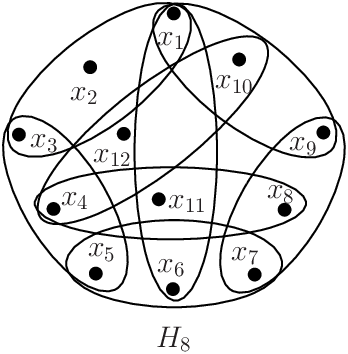}\hspace{20pt}
\includegraphics[scale=0.6]{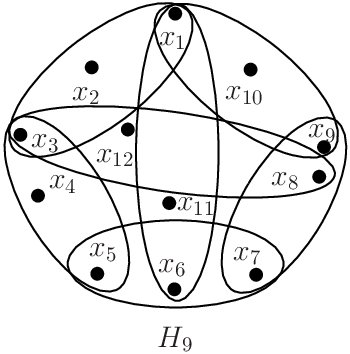}\hspace{20pt}\\
\includegraphics[scale=0.6]{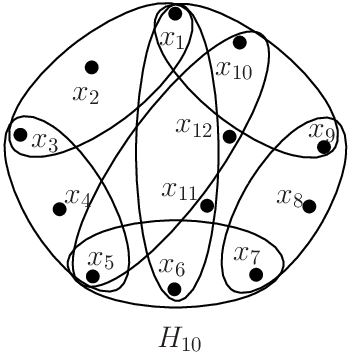}\hspace{20pt}
\includegraphics[scale=0.6]{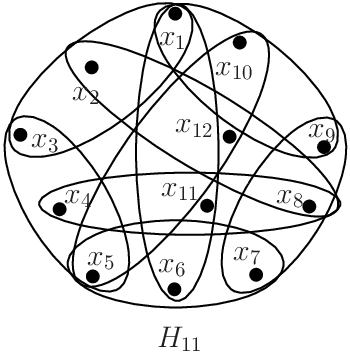}
\end{center}
\end{figure}

\clearpage
\vspace{2mm}
{\raggedright \bf {Appendix $\mathrm{II}$}}
\vspace{2mm}

\vspace{2mm}
{\raggedright \bf {Figures and explanations for Section 4}}
\vspace{2mm}

This appendix supplies all figures and detailed proofs for Section 4.
\begin{figure}[!hbpt]
\begin{center}
\includegraphics[scale=0.6]{3.eps}\hspace{20pt}
\includegraphics[scale=0.6]{4.eps}\hspace{20pt}
\includegraphics[scale=0.6]{5.eps}\hspace{20pt}\\
\includegraphics[scale=0.6]{6.eps}\hspace{20pt}
\includegraphics[scale=0.6]{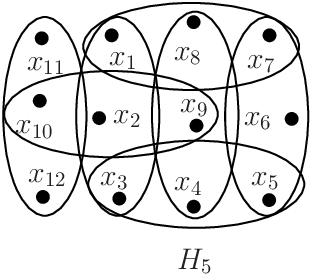}\hspace{20pt}
\includegraphics[scale=0.6]{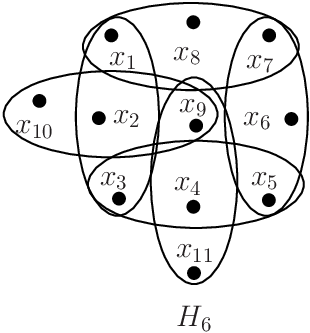}\hspace{20pt}\\
\includegraphics[scale=0.6]{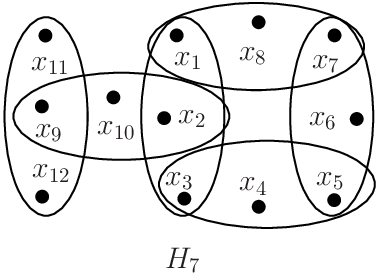}\hspace{20pt}
\includegraphics[scale=0.6]{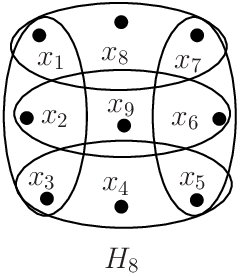}\hspace{20pt}
\includegraphics[scale=0.6]{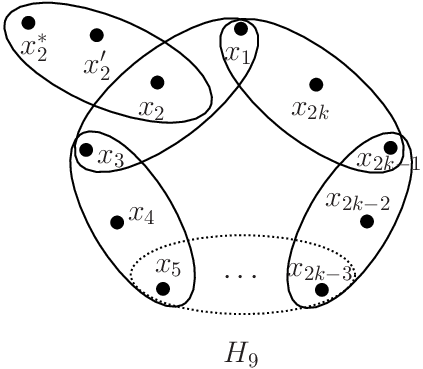}
\end{center}
\end{figure}

\vskip 3mm
\end{spacing}
\end{document}